\documentclass[11pt]{amsart}
\usepackage[utf8]{inputenc}
\usepackage[T1]{fontenc}
\usepackage[english]{babel}
\usepackage{amsmath,amssymb,amsthm,mathrsfs}
\usepackage{hyperref}

\numberwithin{equation}{section}

\theoremstyle{plain}
\newtheorem{theorem}{Theorem}

\theoremstyle{definition}

\title{Normal forms of equivariantly stable function germs}
\author{I.\,A.~Proskurnin}
\address{National Research University Higher School of Economics, Moscow, Russia}
\email{dazai131@yahoo.com}
\date{December 24, 2026}


\begin{document}

\begin{abstract}
We prove that any equivariantly stable germ of an analytic $\mathbb{Z}_p$-invariant function can be reduced to an invertible polynomial by a local equivariant change of coordinates.
\end{abstract}

\thanks{This research was carried out within the framework of project HSE-BR-2025-059 of the Basic Research Program at the National Research University Higher School of Economics (HSE University).}

\maketitle

\section{Introduction}

Equivariantly stable function germs are the equivariant analogue of Morse function germs in singularity theory: they are the ``simplest among simple germs,'' i.e., the starting point for the classification of simple invariant singularities. The classification of simple invariant germs is a very difficult problem and, at present, has been completed only for actions of groups of orders 2 and 3 (\cite{1,2}). Thus, it seems natural to consider a simplified version of this problem and classify equivariantly stable singularities. This is carried out in the present paper for a group of prime order.

\medskip

In previous works (\cite{3,4}), a coarse classification of equivariantly stable germs was obtained:

\begin{theorem}
If $f$ is an equivariantly stable germ invariant under a linear action $\tau$ of a group of prime order $\mathbb{Z}_p$, then the local algebra $Q_f$, as a representation of $\mathbb{Z}_p$, is isomorphic to one of the following four representations:

1) $\tilde{\mathbb{C}}$, $\det(\tau) = 1$;

2) $\tilde{\mathbb{C}} \oplus W \oplus W$, $\det(\tau) = 1$;

3) $W \otimes \det(\tau)$;

4) $\det(\tau) \oplus \det(\tau) \oplus (W \otimes \det(\tau))$.
\end{theorem}

Here $W$ is the representation of $\mathbb{Z}_p$ obtained by restricting the regular representation to the hyperplane $\{x_1 + \ldots + x_p = 0\}$, $\tilde{\mathbb{C}}$ is the trivial one-dimensional representation, and $\det(\tau)$ is the one-dimensional representation corresponding to the character $\det(\tau)$.

\medskip

In this paper, we develop this result and classify equivariantly stable germs up to right equivalence:

\begin{theorem}
Let $\tau$ be an action of a group $\mathbb{Z}_p$ of odd prime order by holomorphic diffeomorphisms on $(\mathbb{C}^n,0)$. Let $f$ be a germ of a holomorphic function that is equivariantly stable with respect to the action $\tau$. If the action $\tau$ has no fixed points outside the origin, the $2$-jet of $f$ vanishes, and $n \geq 2$, then there exists a coordinate system in which the action $\tau$ is linear and diagonal, and $f$ has one of the following normal forms:

1) $x_1^{d_1} x_2 + x_2^{d_2} x_3 + \ldots + x_n^{d_n} x_1$, $d_1 \ldots d_n = p + (-1)^n$, $d_i \geq 2$;

2) $x^2 y + y^p$;

3) $x^3 + y^3$, $p = 3$.
\end{theorem}

Strictly speaking, the third normal form is a variant of the first one, since the germs $x^3 + y^3$ and $x^2 y + x y^2$ are right-equivalent. However, following the logic of the proof, it is natural to arrange the cases ``in decreasing order of generality.''

The one-variable case is trivial, since any analytic germ of a $\mathbb{Z}_p$-invariant function of one variable is right-equivalent to $x^{kp}$.

The condition that $f$ has zero $2$-jet follows from the fact that an invariant germ with nonzero $2$-jet can be reduced by an equivariant change of coordinates to the form $f = Q(x_1, \ldots, x_k) + h(x_{k+1}, \ldots, x_n)$, where $Q$ is a nondegenerate quadratic form and $h$ has zero $2$-jet. If $f$ is equivariantly stable, then so is $h$ (with respect to the induced action on the kernel of $Q$), so the problem reduces to classifying stable germs with zero $2$-jet. For similar reasons, we require that the action $\tau$ has no fixed points outside the origin: if $x_i$ is a fixed coordinate, then the monomial $x_i^2$ is invariant, and a stable germ $f$, being generic, contains this monomial. By the previous remark, the problem again reduces to classifying stable singularities with zero $2$-jet.

\medskip

All the resulting normal forms are Berglund--H\"ubsch invertible polynomials (\cite{5,6}). This fact is quite remarkable, as invertible polynomials were originally discovered as the ``simplest'' singularities in a different context: namely, as quasihomogeneous polynomials with isolated critical points having the smallest possible number of monomials.

\section{Definitions and Preliminary Results}

In a suitable local coordinate system, any smooth action of a finite group on $(\mathbb{C}^n,0)$ can be linearized (see, e.g., \cite{7}). Coordinates in which the action is linear can be written explicitly as $y = \frac{1}{|G|} \sum\limits_{g \in G} (dg(0))^{-1} g$. We will use the fact that this formula defines a local coordinate system in which the group action is linear.

For a germ $f$ of an analytic function, the Jacobian ideal $\langle \frac{\partial f}{\partial x_1}, \ldots, \frac{\partial f}{\partial x_n} \rangle$ in the ring of germs of analytic functions is denoted by $J_f$, and the Jacobian algebra $\mathbb{C}\{x_1, \ldots, x_n\} / J_f$ is denoted by $Q_f$. Note that (which is important for our further arguments) one can always choose a monomial basis in $Q_f$, i.e., a basis consisting of monomials.

The dimension of $Q_f$ is called the \textbf{Milnor number} of the germ $f$ and is denoted by $\mu(f)$. The finiteness of $\mu(f)$ is equivalent to the critical point of $f$ being isolated.

If a germ $f$ is invariant under the action of a group $G$, then $J_f$ is also invariant, and $G$ acts on $Q_f$ by coordinate changes: $g \circ h(x) = h(g^{-1}(x))$. This action is linear; the isomorphism class of the corresponding representation of $G$ on $Q_f$ is called the \textbf{equivariant Milnor number} of the germ $f$ and is denoted by $\mu_G(f)$. The symbol $\nu(f)$ denotes the multiplicity of the trivial representation in $\mu_G(f)$, i.e., the dimension of the subspace of $G$-invariant elements in $Q_f$.

If $f = U(x_1, \ldots, x_k) + h(x_{k+1}, \ldots, x_n)$, where $U$ is a nondegenerate quadratic form, then the algebras $Q_f$ and $Q_h$ are isomorphic (and if $f$ is invariant, they are isomorphic as representations as well); in particular, $\mu(f) = \mu(h)$ and $\nu(f) = \nu(h)$.

Recall that a polynomial $f$ is called quasihomogeneous of quasidegree $d \in \mathbb{Q}_{>0}$ with weights $q_1, \ldots, q_n \in \mathbb{Q}_{>0}$ if for every monomial $\prod x_i^{d_i}$ appearing in $f$ the equality $\sum q_i d_i = d$ holds. If $d = 1$ (which can always be achieved by multiplying the degree and weights by $d^{-1}$), we simply speak of a quasihomogeneous polynomial with weights $q_i$.

We will need the following two facts about quasihomogeneous polynomials:

1) $f$ is quasihomogeneous of quasidegree $d \in \mathbb{Q}_{>0}$ with weights $q_1, \ldots, q_n \in \mathbb{Q}_{>0} \iff \sum\limits_{i=1}^n q_i \frac{\partial f}{\partial x_i} = df$.

2) If $f$ has an isolated critical point at the origin, then $\mu(f) = \prod\limits_{i=1}^n \left(\frac{d}{q_i} - 1\right)$. In particular, if $d = 1$, then $\mu(f) = \prod\limits_{i=1}^n \left(\frac{1}{q_i} - 1\right)$.

The following theorem is quite elementary, though I have not found a proof of it in the literature:

\begin{theorem}
Let $f$ be a germ of an analytic function with zero $2$-jet and an isolated critical point at the origin. If $f$ satisfies the condition $\sum\limits_{i=1}^n \lambda_i \frac{\partial f}{\partial x_i} = f$ with $\lambda_i \in \mathbb{C}$, then $\lambda_i \in \mathbb{Q}_{>0}$, i.e., $f$ is a quasihomogeneous polynomial.
\end{theorem}

\begin{proof}
Since the Milnor number is finite, for each variable $x_i$ the Taylor series of $f$ contains a monomial of the form $x_i^a$ or $x_i^b x_j$. Let $K$ be a set of such monomials, one for each variable $x_i$. Define a map $\sigma \colon \{1, \ldots, n\} \longrightarrow \{1, \ldots, n\}$ by setting $\sigma(i) = i$ if $x_i^a \in K$, and $\sigma(i) = j$ if $x_i^b x_j \in K$.
Once $\sigma$ is defined, the monomials in $K$ can be written uniformly as $x_i^{d_i} x_{\sigma(i)}$.

Then $d_i \lambda_i + \lambda_{\sigma(i)} = 1$ by the quasihomogeneity condition for $f$ with complex weights. We prove that the system of equations $d_i \lambda_i + \lambda_{\sigma(i)} = 1$ has a unique solution in rational numbers.

Consider the functional graph of the map $\sigma$. It consists of a collection of cycles with trees attached to them. On each cycle, the system is solved uniquely: let $\{i_1, \ldots, i_k\}$ form a cycle under $\sigma$ (i.e., $\sigma(i_1) = i_2, \sigma(i_2) = i_3, \ldots, \sigma(i_k) = i_1$). Iterating $\lambda_{i_k} d_{i_k} + \lambda_{\sigma(i_k)} = 1$ along powers of $\sigma$, we obtain
\begin{equation}\nonumber
\lambda_{i_k} = \frac{A_k}{1 + (-1)^{k-1} \prod\limits_{l=1}^{k} d_{i_l}}, \qquad A_k = \sum\limits_{j=0}^{k-1} (-1)^j d_{i_{k-1}} \ldots d_{i_{k-j}}.
\end{equation}
It is easy to see that for $d_i \geq 2$, the solution to this equation is positive, rational, and strictly less than $\frac{1}{2}$. Since $\{i_1, \ldots, i_k\}$ form a cycle, the iteration can start at any index, so the same inequality holds for every vertex in the cycle. On the trees, the system is solved uniquely starting from a vertex attached to a cycle: $d_i \lambda_i + \lambda_{\sigma(i)} = 1$, i.e., $\lambda_i = \frac{1 - \lambda_{\sigma(i)}}{d_i}$. If $\sigma(i)$ lies in a cycle and $0 < \lambda_{\sigma(i)} < \frac{1}{2}$, then $0 < \frac{1 - \lambda_{\sigma(i)}}{d_i} < \frac{1}{2}$ as well. The remaining values for indices $i$ on the trees are obtained by induction.
\end{proof}

If $f$ has a nonzero $2$-jet or is degenerate, the theorem fails because the weights are not uniquely determined. For example, for $f = xy$, there exist infinitely many suitable weight systems, including complex ones.

\section{Equivariantly Stable Function Germs and Their Properties}

Denote by $\mathfrak{m}_G$ the maximal ideal in the ring of germs of $G$-invariant analytic functions on $(\mathbb{C}^n,0)$. Consider $\mathcal{O}^{r}_{G}$, the space of $r$-jets of function germs $(\mathbb{C}^n,0) \longrightarrow (\mathbb{C},0)$ that are invariant under the action of a finite group $G$ and have a critical point at the origin. The group $D^r_G$ of $r$-jets of $G$-equivariant diffeomorphisms $(\mathbb{C}^n,0) \longrightarrow (\mathbb{C}^n,0)$ acts on this space.

A germ of a $G$-invariant function $f \colon (\mathbb{C}^n,0) \longrightarrow (\mathbb{C},0)$ with a critical point at the origin is called \textbf{equivariantly stable} if for all sufficiently large $r$, the $D^r_G$-orbit of the $r$-jet of $f$ in $\mathcal{O}^{r}_{G}$ is an open set.

In previous works (\cite{3,4}), the following facts about equivariantly stable singularities were established:

1) If $f$ is equivariantly stable, then $\mu(f) < \infty$.

2) A germ $f$ is equivariantly stable if and only if $\nu(f) = 1$.

3) The existence of equivariantly simple singularities for a given action of a finite group $G$ is equivalent to the existence of equivariantly stable ones.

Property 2 implies that in a suitable coordinate system, an equivariantly stable germ is a quasihomogeneous polynomial: if $\nu(f) = 1$, then the only invariant basis element of the local algebra of $f$ is $1$. This means that $f$ is the zero element in its local algebra, i.e., $f \in J_f$. By Saito's theorem (\cite{8}), if $f \in J_f$, then in some coordinate system $f$ can be reduced to a quasihomogeneous polynomial. We prove that this change of coordinates can be chosen so that the group action is diagonal:
\pagebreak
\begin{theorem}
Let $f$ be a germ that is equivariantly stable with respect to an action of the group $\mathbb{Z}_p$ having no fixed points outside the origin. Suppose $j^2(f) = 0$. Then there exist a coordinate system $x_1, \ldots, x_n$ and rational numbers $q_1, \ldots, q_n$ such that:

1) the group $\mathbb{Z}_p$ acts diagonally in the coordinates $x_i$;

2) $\sum\limits_{i=1}^n q_i x_i \frac{\partial f}{\partial x_i} = f$.
\end{theorem}

\begin{proof}
In order not to repeat the proof of Saito's theorem from scratch in an equivariant form, we recall the structure of the original proof.

Saito proves that if there exists a first-order differential operator $D$ such that $Df = f$, then there exists a decomposition $D = D_S + D_N$ of $D$ into a sum of a semisimple and a nilpotent operator such that $D_S D_N = D_N D_S$, $D_S f = f$, and $D_N f = 0$. One then finds coordinates $y_i$ in which the Jacobian matrix of $D_S$ is a constant diagonal matrix, i.e., $D_S = \sum\limits_{i=1}^{n} \lambda_i y_i \frac{\partial}{\partial y_i}$ for some $\lambda_i \in \mathbb{C}$. After this change of coordinates, the identity $D_S f = f$ yields $\sum\limits_{i=1}^{n} \lambda_i y_i \frac{\partial f}{\partial y_i} = f$, meaning that in the new coordinates $f$ is quasihomogeneous (a priori with complex weights, which by Theorem~3 are positive rational numbers\footnote{Strictly speaking, Saito did not use this theorem, and the final step of his proof was somewhat different since he did not assume that $f$ has zero $2$-jet. For our purposes, however, this makes no difference.}).

Now we turn to our proof. If $Df = f$ and $f$ is an invariant germ, then by averaging over the group action we may assume that the operator $D$ is equivariant. Then the summands $D_S$ and $D_N$ in its decomposition into semisimple and nilpotent parts are also equivariant: $D_S$ and $D_N$ are defined as the limits as $r \to \infty$ of the diagonalizable and nilpotent components in the Jordan decomposition of $D$ on the space of $r$-jets (see \cite{8,9}). By the equivariance of $D$, we have $g D_S g^{-1} + g D_N g^{-1} = D$ for all $g \in G$, and by the uniqueness of the Jordan decomposition it follows that $g D_S g^{-1} = D_S$ and $g D_N g^{-1} = D_N$.

Using the equivariance of $D_S$ and Saito's theorem, we obtain a coordinate system in which $\sum\limits_{i=1}^{n} q_i y_i \frac{\partial f}{\partial y_i} = f$ with $q_i \in \mathbb{Q}$, and the differential operator $D_S = \sum\limits_{i=1}^{n} q_i y_i \frac{\partial}{\partial y_i}$ is equivariant. In this coordinate system, the action of $\mathbb{Z}_p$ itself is still nonlinear. Our goal is to bring the $\mathbb{Z}_p$-action to linear diagonal form by a coordinate change preserving the operator $\sum\limits_{i=1}^{n} q_i y_i \frac{\partial}{\partial y_i}$.

The linear parts of the maps $g \in \mathbb{Z}_p$ are diagonalizable, and since they commute with $D_S$, we can find coordinates $z_i$ in which the linear parts of $g$ are diagonal while $D_S$ retains the form $\sum\limits_{i=1}^{n} q_i z_i \frac{\partial}{\partial z_i}$.

Let $g$ be a generator of $\mathbb{Z}_p$ and let $\alpha_i$, $i = 1, \ldots, n$, be the diagonal entries of the linear part of $g$. Define a new coordinate system $x_i$ by applying Bochner averaging to the coordinates $z_i$: $x_i = \frac{1}{p} \sum\limits_{r=0}^{p-1} \alpha_i^r (g^{-r})_i$. Clearly, the action of $\mathbb{Z}_p$ is diagonal in these coordinates.

It remains to verify that this coordinate change preserves $D_S$.

Observe that the condition $g D_S = D_S g$ implies that the maps $g \in G$ are quasihomogeneous: substituting $h = y_i$ into $g D_S(h) = D_S g(h)$ yields $g(q_i y_i) = D_S((g^{-1})_i)$, i.e., $q_i (g^{-1})_i = D_S((g^{-1})_i)$. Moreover, the $i$-th component of $g$ always has quasidegree $q_i$ (with respect to the weights $q_1, \ldots, q_n$). Hence $D_S(x_i) = q_i x_i$. Therefore, in the coordinates $x_i$ we obtain
$$
\sum\limits_{i=1}^{n} q_i z_i \frac{\partial}{\partial z_i} = \sum\limits_{i=1}^{n} q_i z_i \left(\sum\limits_{j=1}^n \frac{\partial x_j}{\partial z_i} \frac{\partial}{\partial x_j}\right) = \sum\limits_{j=1}^n \left(\sum\limits_{i=1}^{n} q_i z_i \frac{\partial x_j}{\partial z_i}\right) \frac{\partial}{\partial x_j} = \sum\limits_{j=1}^n D_S(x_j) \frac{\partial}{\partial x_j} = \sum\limits_{j=1}^n q_j x_j \frac{\partial}{\partial x_j}. \qedhere
$$
\end{proof}

Note that, importantly for our subsequent arguments, one of the cases in the classification of Theorem~1 does not actually occur:

\begin{theorem}
For $\det(\tau) = 1$, there does not exist an invariant germ whose equivariant Milnor number is equal to $\tilde{\mathbb{C}} \oplus W \oplus W$.
\end{theorem}

\begin{proof}
Suppose to the contrary that $Q_f \cong \tilde{\mathbb{C}} \oplus W \oplus W$. The Hessian determinant $H_f$ of the germ $f$ is a nonzero element of $Q_f$. If $\det(\tau) = 1$, then $H_f$ is invariant. However, the only invariant elements in $Q_f$ are constants. Thus $H_f$ does not vanish at the origin, so $f$ is a Morse germ and $Q_f \cong \tilde{\mathbb{C}}$.
\end{proof}

Consequently, for an equivariantly stable germ $f$, we have $\mu(f) \leq p + 1$ (since the representation $W$ has dimension $p - 1$). Moreover, the possible values of the Milnor number of an equivariantly stable germ are $1, p - 1, p + 1$, and for a germ with zero $2$-jet only the latter two are possible. This fact will be used below.

\section{The Invertible Skeleton of a Stable Singularity}

In this section, we prove that the Taylor series of a stable germ with zero $2$-jet in a suitable coordinate system always contains monomials forming (up to a permutation of coordinates) one of the normal forms of Theorem~2. We assume that a coordinate system from Theorem~4 has already been chosen. Fix a generator $\epsilon$ of $\mathbb{Z}_p$ and write $\epsilon x_j = e^{\frac{2\pi i w_j}{p}} x_j$, where $w_j \in \mathbb{N}$ and $0 < w_j < p$.

Define a map $\sigma \colon \{1, \ldots, n\} \longrightarrow \{1, \ldots, n\}$ as in the proof of Theorem~3: since a stable germ has finite Milnor number, for every variable $x_i$ the Taylor series of $f$ contains a monomial of the form $x_i^a$ or $x_i^b x_j$. Let $K$ be a set of such monomials, one for each variable $x_i$. Set $\sigma(i) = i$ if $x_i^a \in K$, and $\sigma(i) = j$ if $x_i^b x_j \in K$. Then the monomials in $K$ can be written as $x_i^{d_i} x_{\sigma(i)}$.

\begin{theorem}
Let $\{i_1, \ldots, i_k\}$ form a cycle under $\sigma$ (i.e., $\sigma(i_1) = i_2, \sigma(i_2) = i_3, \ldots, \sigma(i_k) = i_1$). Then:

1) $q_{i_l} d_{i_l} + q_{\sigma(i_l)} = 1$, $l = 1, \ldots, k$;

2) $\prod\limits_{l=1}^k d_{i_l} = \prod\limits_{l=1}^k \left(\frac{1}{q_{i_l}} - 1\right)$;

3) $\prod\limits_{l=1}^k d_{i_l} \geq p + (-1)^k$.
\end{theorem}

\begin{proof}
The first property follows immediately from the fact that $f$ is quasihomogeneous with weights $q_i$ and contains the monomials under consideration.

The second is obtained by rewriting the first as $\frac{1}{q_i} - 1 = \frac{d_i q_i}{q_{\sigma(i)}}$ and taking the product over $l$ from $1$ to $k$.

For the third property, invariance implies $w_i d_i + w_{\sigma(i)} \equiv 0 \pmod p$. Traversing the entire cycle yields $w_i \equiv (-1)^k \left(\prod\limits_{l=1}^k d_{i_l}\right) w_i \pmod p$, i.e., $\prod\limits_{l=1}^k d_{i_l} \equiv (-1)^k \pmod p$. Since $d_i \geq 2$, the claim follows.
\end{proof}

We separately record the relation already encountered in Theorem~3, which will be needed for the next theorem: iterating $q_{i_k} d_{i_k} + q_{\sigma(i_k)} = 1$ along powers of $\sigma$ gives
\begin{equation}
q_{i_k} = \frac{A_k}{1 + (-1)^{k-1} \prod\limits_{l=1}^{k} d_{i_l}}, \qquad A_k = \sum\limits_{j=0}^{k-1} (-1)^j d_{i_{k-1}} \ldots d_{i_{k-j}}.
\end{equation}
Since $\{i_1, \ldots, i_k\}$ form a cycle, an analogous formula holds for every vertex in the cycle.

\begin{theorem}
If $p > 3$, then the map $\sigma$ is either a cyclic permutation, or $n = 2$ and $\sigma(1) = 2$, $\sigma(2) = 2$ (up to interchanging the two indices). If $p = 3$, then two cycles of length $1$ are added to these possibilities.
\end{theorem}

\begin{proof}
Since $f$ is a quasihomogeneous polynomial, $\mu(f) = \prod\limits_{i=1}^{n} \left(\frac{1}{q_i} - 1\right)$. This product decomposes into factors corresponding to the cycles of $\sigma$ and vertices not belonging to any cycle. By the previous theorem, each factor corresponding to a cycle is at least $p - 1$.

Consider first the case $p > 3$.

If there are at least $2$ cycles, then $\mu(f) \geq (p - 1)^2 > p + 1$. Hence $\sigma$ has a unique cycle. Let $i$ be a vertex not belonging to the cycle, and let $\sigma(i) = j$. Then $q_i d_i + q_j = 1$, so $q_i = \frac{1 - q_j}{d_i}$ and $\frac{1}{q_i} - 1 = \frac{d_i}{1 - q_j} - 1 > 1$. Thus, variables outside the cycle contribute a factor strictly greater than $1$ to $\mu(f)$. Since for any cycle $\{i_1, \ldots, i_k\}$ we have $\prod\limits_{l=1}^k \left(\frac{1}{q_{i_l}} - 1\right) \equiv (-1)^k \pmod p$, a cycle of even length satisfies $\prod\limits_{l=1}^k \left(\frac{1}{q_{i_l}} - 1\right) \geq p + 1$, leaving no variables outside the cycle.

Suppose the cycle has odd length. If $\mu(f) = p - 1$, we are done: there can be no elements outside the cycle, since each cycle contributes at least $p - 1$ to the product for $\mu(f)$ and each element outside the cycle contributes a factor strictly greater than $1$.

It remains to consider the case $\mu(f) = p + 1$. For any $i$ outside the cycle, $\frac{1}{q_i} - 1 = \frac{d_i}{1 - q_j} - 1 \geq \frac{1 + q_j}{1 - q_j}$. Consider a vertex $i$ outside the cycle such that $j = \sigma(i)$ lies in the cycle. Then $q_j \geq \frac{1}{p}$: by formula~(4.1) and the fact that the product of $d_l$ over the cycle equals $p - 1$, we obtain $q_j = \frac{A}{p}$ with $A \in \mathbb{N}$. In particular, $q_j = \frac{1}{p}$ is only possible for a cycle of length $1$. Then $\frac{1 + q_j}{1 - q_j} \geq \frac{p + 1}{p - 1}$. It follows that there is at most one vertex $i$ outside the cycle, and this occurs only when the cycle has length $1$ and $d_i = 2$ (as this is the only case where $\frac{d_i}{1 - q_j} - 1 = \frac{1 + q_j}{1 - q_j}$).

In the case $p = 3$, there is either $1$ cycle of length $2$ or $2$ cycles of length $1$: since for a cycle $\prod\limits_{i=1}^k \left(\frac{1}{q_i} - 1\right) = \prod\limits_{i=1}^k d_i$, the Milnor number of a stable function does not exceed $4$, and $d_i \geq 2$, the length of a cycle cannot exceed $2$. The absence of vertices outside the cycles is proved in the same way as in the previous cases.
\end{proof}

Clearly, the last theorem means that in a suitable coordinate system, the Taylor series of a germ $f$ equivariantly stable with respect to $\mathbb{Z}_p$ contains (up to a permutation of coordinates) a set of monomials forming either the polynomial $x_1^{d_1} x_2 + x_2^{d_2} x_3 + \ldots + x_n^{d_n} x_1$ with $d_1 \ldots d_n = p + (-1)^n$, $d_i \geq 2$, or the polynomial $x^2 y + y^p$, or the polynomial $x^3 + y^3$ for $p = 3$. We call these polynomials the \textbf{invertible skeletons} of $f$.

Note also that for each of these polynomials we can uniquely write down the group action under which it is invariant. In the case $x_1^{d_1} x_2 + x_2^{d_2} x_3 + \ldots + x_n^{d_n} x_1$ with $d_1 \ldots d_n = p + (-1)^n$, this relation implies that $\mathbb{Z}_p$ coincides with the full group of diagonal automorphisms of $x_1^{d_1} x_2 + x_2^{d_2} x_3 + \ldots + x_n^{d_n} x_1$, which is isomorphic to $\mathbb{Z}_{d_1 \ldots d_n + (-1)^{n-1}}$ and acts on $\mathbb{C}^n$ by
\begin{equation}\nonumber
g \circ (x_1, \ldots, x_n) = (\epsilon x_1, \epsilon^{-d_1} x_2, \ldots, \epsilon^{(-1)^{n-2} d_1 \ldots d_{n-2}} x_{n-1}, \epsilon^{(-1)^{n-1} d_1 \ldots d_{n-1}} x_n).
\end{equation}
Here $g$ is a generator of $\mathbb{Z}_{d_1 \ldots d_n + (-1)^{n-1}}$ and $\epsilon$ is a primitive $(d_1 \ldots d_n + (-1)^{n-1})$-th root of unity.

For the cases $x^2 y + y^p$ and $x^3 + y^3$ ($p = 3$), the corresponding actions are also easily written down: they are $g \circ (x,y) = (\epsilon x, \epsilon^{p-2} y)$ and $g \circ (x,y) = (\epsilon x, \epsilon y)$ ($x^3 + y^3$ is also invariant under $g \circ (x,y) = (\epsilon x, \epsilon^2 y)$, but this action is real, and its stable polynomial is $xy$).

\pagebreak

\section{Proof of the Main Theorem}

It remains to prove that an equivariantly stable germ $f$ is right-equivalent to its invertible skeleton.

When the invertible skeleton is $x^2 y + y^p$ or $x^3 + y^3$, the proof follows from the (equivariant) theorem on the normal form of a semiquasihomogeneous function (see, e.g. \cite{10}): $x^2 y + y^p$ and $x^3 + y^3$ are composed of monomials of minimal quasidegree (with weights $w_i$) invariant under the corresponding action. Therefore (to be specific, consider the case $x^2 y + y^p$), any germ invariant under this action has the form $a x^2 y + b y^p + \{\text{h.o.t.}\}$, where $\{\text{h.o.t.}\}$ denotes terms lying above the Newton diagram of $x^2 y + y^p$. Since for nonzero $a,b$ the local algebra of $a x^2 y + b y^p$ contains no superdiagonal invariant monomials, a generic such germ is reduced to $x^2 y + y^p$ by an equivariant change of coordinates. The proof for $x^3 + y^3$ is completely analogous, except that one must also reduce the principal cubic part of $f$ to normal form.

It remains to consider the case where the invertible skeleton of $f$ is $x_1^{d_1} x_2 + x_2^{d_2} x_3 + \ldots + x_n^{d_n} x_1$.

Assume first that $n > 2$. Any monomials of $f$ not appearing in $f_0 = x_1^{d_1} x_2 + x_2^{d_2} x_3 + \ldots + x_n^{d_n} x_1$ must be quasihomogeneous with the same weights as $f_0$ (recall that we work in a coordinate system where $f$ is quasihomogeneous) and invariant under the group of diagonal symmetries of $f_0$ (which, as noted earlier, equals $\mathbb{Z}_p$). Let $A$ be the exponent matrix of $f_0$ (i.e., $A_{i,i} = d_i$, $A_{i, i+1 \pmod n} = 1$, and $A_{ij} = 0$ otherwise). It is easy to see that a monomial $m = \prod x_i^{v_i}$ is invariant under $\mathbb{Z}_p$ if and only if $v = (v_1, \ldots, v_n)$ is an integer linear combination $\sum c_i r_i$ of the rows $r_i$ of $A$. On the other hand, the quasidegree of $m$ is $\sum q_i v_i = \sum\limits_i c_i \sum\limits_j A_{i,j} q_j = \sum\limits_i c_i$. Thus, requiring the quasidegree of $m$ to be $1$ gives $\sum\limits_i c_i = 1$. Suppose there exists a linear combination $v = \sum c_i r_i$ with nonnegative coordinates and $\sum\limits_i c_i = 1$ that is distinct from each row $r_i$. Then some $c_i$ must be negative. Since $v_j = c_j d_j + c_{j-1 \pmod n} \geq 0$, we get $c_{j-1 \pmod n} \geq -d_j c_j$. Hence, if $c_j < 0$, then $c_{j-1 \pmod n} > 0$ and $c_{j-1 \pmod n} \geq -d_j c_j \geq 2|c_j|$ because $d_j \geq 2$. Consequently, $\sum c_i = 1$ is possible only if among the $c_j$ one is negative, one is positive, and all others are zero, with $d_j = 2$ and $c_j = -1$. However, in that case $v_{j+1 \pmod n} = c_j < 0$, so no such tuple $c$ exists.

Thus, for $n > 2$, there are simply no invariant monomials of the required quasidegree other than those in $f_0$, and $f$ is reduced to $f_0$ merely by rescaling the coordinates.

For $n = 2$, we obtain either $c_1 = 2, c_2 = -1, d_2 = 2$ or $c_1 = -1, c_2 = 2, d_1 = 2$. Hence $f$ has the form (in the first case) $a x^{\frac{p+1}{2}} y + b x y^2 + c x^p$. Reduction to the normal form again reduces to applying the theorem on the normal form of a semiquasihomogeneous function. The second case is treated analogously.

\end{document}